\documentclass[11pt]{amsart}

\usepackage{geometry}
\usepackage{amsfonts, amssymb, amscd}

\usepackage[symbol]{footmisc}

\usepackage{bm}

\usepackage{verbatim}
\usepackage{mathrsfs}
\usepackage{graphicx}
\usepackage[nospace,noadjust]{cite}
\usepackage[all]{xy}
\usepackage{tikz-cd}
\usepackage{subcaption}
\usepackage{subfiles}
\usepackage[toc,page]{appendix}
\usepackage{mathtools}
\usepackage{comment}
\usepackage{enumerate}
\usepackage{enumitem}

\graphicspath{{images/}}

\usepackage{xcolor}
\usepackage{hyperref}
\hypersetup{colorlinks=true,linkcolor=blue,citecolor=blue,urlcolor=blue,pdfauthor={Guodu Chen},pdftitle={A note on boundedness of complements for generalized pairs}}

\newcommand{\cO}{\mathcal{O}}

\newcommand{\Supp}{\operatorname{Supp}}
\newcommand{\mult}{\operatorname{mult}}

\newcommand{\codim}{\operatorname{codim}}

\newcommand{\Pp}{\mathbb{P}}
\newcommand{\Qq}{\mathbb{Q}}

\newcommand{\Rr}{\mathbb{R}}

\newcommand{\Zz}{\mathbb{Z}}

\newcommand{\cN}{\mathcal{N}}

\newcommand{\bM}{\mathbf{M}}
\newcommand{\bN}{\mathbf{N}}

\newcommand{\proj}{\operatorname{Proj}}
\newcommand{\Div}{\operatorname{div}}

\newcommand{\lf}{\lfloor}
\newcommand{\rf}{\rfloor}

 \usepackage{todonotes}

\theoremstyle{plain}
\newtheorem{thm}{Theorem}[section]

\theoremstyle{definition}
\newtheorem{defn}[thm]{Definition}

\theoremstyle{plain}
\newtheorem{theorem}[thm]{Theorem}
\newtheorem{lemma}[thm]{Lemma}
\newtheorem{proposition}[thm]{Proposition}
\newtheorem{corollary}[thm]{Corollary}
\theoremstyle{definition}

\begin{document}

\title[A note on boundedness of complements for generalized pairs]{A note on boundedness of complements for~generalized~pairs}
\author{Guodu Chen}
\address{School of Mathematical Sciences, Shanghai Jiao Tong University, 800 Dongchuan Road, Shanghai 200240, China}
\email{chenguodu@sjtu.edu.cn}

\begin{abstract}
In this note, we prove the boundedness of complements for generalized pairs of Fano type admitting an $\Rr$-complement, under the assumption that the rational boundary coefficients belong to a DCC set. 
\end{abstract}

\date{\today}
\maketitle
\pagestyle{myheadings}\markboth{\hfill  Guodu Chen \hfill}{\hfill A note on boundedness of complements for generalized pairs\hfill}


\section{Introduction}

We work over the complex numbers.

In \cite[Theorem~17]{sho}, Shokurov established the boundedness of complements of lc type for pairs under certain assumptions. He also stated the corresponding result for bd-pairs in \cite[Addendum~61]{sho}. More recently, following Shokurov's idea, the author, Han, He, and Xie proved the boundedness of complements for generalized pairs with arbitrary boundary coefficients admitting a klt $\Rr$-complement \cite[Theorem~1.1]{chhx}. As an application, they gave a short proof of Shokurov's theorem for pairs admitting an $\Rr$-complement, assuming only that the rational boundary coefficients belong to a DCC set \cite[Theorem~9.1]{chhx}. However, as observed in \cite[Remark~9.10]{chhx}, the perturbation argument used in the proof for pairs does not directly extend to generalized pairs, since it may change the nef part.

The purpose of this note is to overcome this difficulty and prove the following theorem. This extends \cite[Theorem~9.1]{chhx} to generalized pairs, settling the remaining case. 

\begin{theorem}\label{main}
Let $d$ and $p$ be positive integers, and $\Gamma\subseteq[0,1]$ a set such that $\Gamma\cap\Qq$ satisfies the DCC. Then there is a finite set $\cN\subseteq p\Zz_{>0}$ depending only on $d,p,$ and $\Gamma$ satisfying the following.

Assume that $(X/Z\ni z,B+\bM)$ is a generalized pair of dimension $d$ such that
\begin{enumerate}
\item $X$ is of Fano type over $Z$,
\item $B\in\Gamma$ and $p\bM$ is b-Cartier, and
\item $(X/Z\ni z,B+\bM)$ admits an $\Rr$-complement.
\end{enumerate}
Then $(X/Z\ni z,B+\bM)$ has an $n$-complement for some $n\in\cN$.
\end{theorem}

We briefly explain the strategy of the proof. The key idea is to pass to one higher dimension. In the classical inductive approach, one often uses adjunction to pass to a lower-dimensional variety and then lifts complements back to $X$. Here we reverse this process. For the role of AI in the development of this approach, see the declaration at the end of the paper.

For simplicity, we assume that $Z$ is a point, $X$ is $\Qq$-factorial, and $p\bM$ descends to a Cartier divisor on $X$. Let $(X,\widetilde B+\bM)$ be an $\Rr$-complement of $(X,B+\bM)$, and $(X,G_0)$ a klt Calabi-Yau pair. Consider the compactified Seifert $\mathbb{G}_m$-bundle $f\colon Y\to X$ associated with $p\bM_X$ (see Section~\ref{pre:seifert}), so that $\dim Y=d+1$ and $Y$ is of Fano type. On $Y$, we can construct a klt Calabi-Yau g-pair $(Y,B_{Y,\epsilon}+\bN)$ such that $p\bN$ is b-Cartier (see Proposition~\ref{prop:bundle}). More precisely, let $S_1$ and $S_2$ be the infinity and zero sections of $f$, respectively. We define
\[
 \bN:=\overline{f^*\bM_X+\frac{1}{p}S_2}.
\] 
Then $p\bN$ is b-Cartier and nef. For sufficiently small $\epsilon>0$, we set
\[
 B_{Y,\epsilon}:=f^*\bigl((1-\epsilon)\widetilde B+\epsilon G_0\bigr)+\left(1-\frac{\epsilon}{p}\right)S_1+\left(1-\frac{1}{p}+\frac{\epsilon}{p}\right)S_2.
\]
Then we have
\[
 K_Y+B_{Y,\epsilon}+\bN_Y \sim_{\Rr}f^*\bigl(K_X+(1-\epsilon)\widetilde B+\epsilon G_0+(1-\epsilon)\bM_X\bigr) \sim_{\Rr}0.
\]
According to \cite[Theorem~1.1]{chhx}, there is an $n$-complement $(Y,B_Y^++\bN)$ of $(Y,B_{Y,\epsilon}+\bN)$ for some $n$ in a finite set depending only on $d$ and $p$. Since $\epsilon$ is small enough, it holds that $B_Y^+\ge S_1+\left(1-\frac{1}{p}\right)S_2$. Since $n(K_Y+B_Y^++\bN_Y)|_F\sim0$, we have $\deg(B_Y^+|_F)=2-\frac{1}{p}$, where  $F\simeq\Pp^1$ is a general fiber of $f$. It follows that $B_Y^+-S_1-(1-\frac{1}{p})S_2$ is vertical over $X$. By Lemma~\ref{lem:seifert-fibers}, there is a boundary $B^+$ on $X$ such that
\[
 B_Y^+=f^*B^++S_1+\left(1-\frac{1}{p}\right)S_2.
\]
Finally, we can show that $(X,B^++\bM)$ is an $n$-complement of $(X,B+\bM)$.

\medskip

\noindent{\bf Acknowledgement.} 
The author was supported by the National Key R\&D Program of China \#2025YFA1018100, NSFC Tianyuan Mathematics Frontier Key Special Program \#12626203, NSFC \#12401055, and the NSF of Shanghai \#24ZR1430000.

\section{Preliminaries}\label{sec:prelim}
For the definitions and the basic results on the singularities of pairs (resp., relative pairs) and the minimal model program, we refer the readers to \cite{km,bchm} (resp., \cite{ch}). 
\subsection*{Arithmetic sets}
A subset $\Gamma\subseteq[0,1]$ satisfies the \emph{descending chain condition} (DCC) if any decreasing sequence $a_1\ge a_2\ge\dots$ in $\Gamma$ stabilizes.

Let $\Gamma\subseteq\Rr$ and let $B:=\sum b_iB_i$ be an $\Rr$-divisor on $X$, where $b_i\in\Rr$ and $B_i$ are the distinct components of $B$.
\begin{itemize}
    \item By $B\in\Gamma$, we mean $b_i\in\Gamma$ for any $i$.  If $B\in\Qq$ (resp., $B\in\Zz$), then we say $B$ is a $\Qq$-divisor (resp., divisor). If $B\ge0$, then we say $B$ is effective.
    \item We define $\lf B\rf:=\sum\lf b_i\rf B_i$ and $\{B\}:=\sum\{b_i\}B_i$.
\end{itemize}

\subsection*{Generalized pairs and singularities}
A \emph{generalized sub-pair} (g-sub-pair for short) $(X/Z,B+\bM)$ consists of a projective morphism $X\to Z$ between normal quasi-projective varieties, an $\Rr$-divisor $B$ on $X$, and a nef over $Z$ b-$\Rr$-divisor $\bM$ on $X$, such that $K_X+B+\bM_X$ is $\Rr$-Cartier. If $B$ is effective, then we call $(X/Z,B+\bM)$ a \emph{generalized pair} (g-pair for short). We refer the readers to \cite[Definition~2.5]{chhx} for the definition of b-divisors.

\smallskip

Let $ (X/Z,B+\bM) $ be a g-(sub-)pair and let $f\colon W\to X$ be a log resolution of $(X,\Supp B)$ on which $\bM$ descends. We may write 
\[
 K_{W} + B_W + \bM_W = f^* ( K_X + B + \bM_X)
\]
for some $ \Rr $-divisor $ B_W$ on $W$, where we assume that $f_*K_W=K_X$. Let $ E $ be a prime divisor on $ W $. The \emph{log discrepancy} of $ E $ with respect to $ (X/Z,B+\bM) $ is defined as 
\[
 a(E, X, B+\bM) :=1-\mult_E B_W . 
\]
We say $(X/Z,B+\bM)$ is \emph{sub-klt} (resp., \emph{sub-lc}) if $a(E,X,B+\bM)>0$ (resp., $a(E,X,B+\bM)\ge0$) for any prime divisor $E$ over $X$. When $B\ge0$, we also say \emph{klt} (resp., \emph{lc}). 

\subsection*{Complements}
Let $(X/Z\ni z, B+\bM)$ be a g-pair. We say that a g-pair $(X/Z\ni z,B^++\bM)$ is an \emph{$\Rr$-complement} of $(X/Z\ni z,B+\bM)$ if over a neighborhood of $z$, $(X/Z,B^++\bM)$ is lc, $B^+\ge B$, and $K_X+B^++\bM_X\sim_\Rr0$. 

Let $n$ be a positive integer. We say that a g-pair $(X/Z\ni z,B^++\bM)$ is an \emph{$n$-complement} of $(X/Z\ni z,B+\bM)$ if, over a neighborhood of $z$, we have
\begin{enumerate}
  \item $(X/Z,B^++\bM)$ is lc, 
  \item $nB^+\ge n\lf B\rf+\lf(n+1)\{B\}\rf$, and
  \item $n(K_X+B^++\bM_X)\sim 0$ and $n\bM$ is b-Cartier.
\end{enumerate}

\begin{theorem}[{\cite[Theorem~1.1]{chhx}}]\label{thm:chhx}
Let $d$ and $p$ be positive integers. Then there exists a finite set $\cN$ of positive integers depending only on $d$ and $p$ satisfying the following.

Assume that $(X/Z\ni z,B+\bM)$ is a g-pair of dimension $d$ such that $p\bM$ is b-Cartier, $X$ is of Fano type over $Z$, and $(X/Z\ni z,B+\bM)$ has an $\Rr$-complement which is klt over a neighborhood of $z$. Then $(X/Z\ni z,B+\bM)$ has an $n$-complement for some $n\in\cN$.
\end{theorem}

\subsection*{Compactified Seifert \texorpdfstring{$\mathbb{G}_m$}{Gm}-bundles}\label{pre:seifert}

Let $X$ be a $\Qq$-factorial normal variety and $D$ an integral Weil divisor on $X$. Following \cite[Definition~2.16]{ascher-et-al}, we define the \emph{compactified Seifert $\mathbb{G}_m$-bundle} associated with $D$ by
\[
 \overline{\pi}_D\colon\overline{Y}_D:=\proj_X\!\left(\bigoplus_{i,j\ge0}\cO_X(iD)t^j\right)\longrightarrow X,
\]
where $\cO_X(iD)t^j$ has degree $i+j$ and $\mathbb{G}_m$-weight $i$. Then $\overline{Y}_D$ is normal and $\overline{\pi}_D$ is projective. Let $X_0$ and $X_\infty$ be the zero and infinity sections of $\overline{\pi}_D$, respectively. Then $X_0\cap X_\infty=\emptyset$.

We recall some standard properties of compactified Seifert $\mathbb{G}_m$-bundles (cf.~\cite[(14)--(16), (18) and Proposition~19]{kollar} and \cite[proof of Proposition~2.20(1)]{ascher-et-al}).

\begin{lemma}\label{lem:seifert-local}
Let $U_0$ be the Cartier locus of $D$, i.e., $U_0$ is the largest open subset of $X$ on which $D$ is locally principal, and $\codim_X(X\setminus U_0)\ge2$. The following statements hold.
\begin{enumerate}[ref=\thelemma(\arabic*)]
  \item\label{lem:seifert-cartier} $\overline{\pi}_D^{-1}(U_0)\simeq\Pp_{U_0}(\cO_{U_0}\oplus\cO_{U_0}(D))$ over $U_0$.
  \item\label{lem:seifert-quotient} Let $x\in X$ be a closed point and $s$ the Cartier index of $D$ at $x$. Then there exist an affine neighborhood $U$ of $x$ and a cyclic cover $\rho\colon\widetilde U\to U$ of degree $s$ such that
  \[
   \rho^*(D|_U)\sim0\text{ and }
   \overline{\pi}_D^{-1}(U)\simeq(\widetilde U\times\Pp^1)/\mu_s \text{ over }U.
  \]
  Here $\mu_s$ acts on $\widetilde U$ via the Galois action and on $\Pp^1$ by $\zeta\cdot[t:v]=[t:\zeta^{-1}v]$. Moreover, both $\rho$ and the quotient morphism $\sigma\colon\widetilde U\times\Pp^1\to\overline{\pi}_D^{-1}(U)$ are \'etale in codimension one.
  \item\label{lem:seifert-ample} The sections $X_\infty$ and $X_0$ are $\Qq$-Cartier, and $X_\infty+X_0$ is ample over $X$.
  \item\label{lem:seifert-fibers} The morphism $\overline{\pi}_D$ is an equidimensional contraction with general fiber $\Pp^1$. For any prime divisor $P$ on $X$, there is a unique prime divisor $D_P$ on $\overline{Y}_D$ mapping onto $P$, and $\overline{\pi}_D^*P=D_P$. Moreover, every vertical prime divisor on $\overline{Y}_D$ is of this form.
  \item\label{lem:seifert-sections} We have $X_\infty-X_0\sim\overline{\pi}_D^*D$ and $K_{\overline{Y}_D}+X_\infty+X_0\sim\overline{\pi}_D^*K_X$.
\end{enumerate}
\end{lemma}

\begin{proof}
(1) follows from the definition since $D$ is Cartier over $U_0$.

\smallskip

(2) Take an affine neighborhood $U$ of $x$ such that $(sD)|_U=\Div_U(a)$ for some $a\in k(X)^*$. Let $\rho\colon\widetilde U\to U$ be the normalization of $U$ in $k(X)(\tau)$, where $\tau^s=a$. By \cite[Definition~2.2.17 and Lemmas~2.2.16, 2.2.18]{kawakita}, $\rho$ is a cyclic cover of degree $s$ and a $\mu_s$-torsor over $U\cap U_0$. We have $\rho^*(D|_U)=\Div_{\widetilde U}(\tau)$.

Let $\mu_s$ act on $\tau$ and $v/t$ with weights $1$ and $-1$, respectively. As in \cite[(18) and the proof of Proposition~19]{kollar}, the maps $b\mapsto b\tau^i(v/t)^i$ identify $\bigoplus_{i\in\Zz}H^0(U,\cO_U(iD))$ with the invariant ring of $\widetilde U\times\mathbb{G}_m$. Taking the summands with $i\ge0$ and $i\le0$ gives the quotients of the charts $t\ne0$ and $v\ne0$, respectively. These glue along $tv\ne0$ as in \cite[(14)]{kollar}. The loci $v=0$ and $t=0$ map onto $X_0$ and $X_\infty$ over $U$, respectively. Since $\mu_s$ acts freely on $\rho^{-1}(U\cap U_0)$ and $\codim_U(U\setminus U_0)\ge2$, both $\rho$ and $\sigma$ are \'etale in codimension one.

\smallskip

(3) By (2), $(t/v)^s$ and $(v/t)^s$ give local equations for $sX_\infty$ and $sX_0$, respectively. Since $\widetilde U$ is affine, $\sigma^*(X_\infty+X_0)=\widetilde U\times\{\infty\}+\widetilde U\times\{0\}$ is ample. Thus (3) follows since $\sigma$ is finite and surjective.

\smallskip

(4) By (1), (2) and Stein factorization, $\overline{\pi}_D$ is an equidimensional contraction with general fiber $\Pp^1$. Thus every vertical prime divisor maps onto a prime divisor on $X$. The rest follows from (1) since $\codim_X(X\setminus U_0)\ge2$.

\smallskip

(5) By (4), it suffices to work over $X_{\mathrm{sm}}$. By (1), the tautological quotient gives $\cO(X_\infty)\simeq\cO(1)$ and $X_0\sim X_\infty-\overline{\pi}_D^*D$. By the relative Euler sequence, we have
\[
 K_{\overline{Y}_D}\sim\overline{\pi}_D^*(K_X+D)-2X_\infty\sim\overline{\pi}_D^*K_X-X_\infty-X_0.\qedhere
\]
\end{proof}

\begin{lemma}\label{lem:seifert-fano}
Assume that $X$ is of Fano type over $Z$. Then $\overline{Y}_D$ is of Fano type over $Z$.
\end{lemma}

\begin{proof}
Since $X$ is of Fano type over $Z$, there is a $\Qq$-boundary $G$ such that $(X,G)$ is klt and $-(K_X+G)$ is ample over $Z$. By Lemma~\ref{lem:seifert-ample}, $X_\infty+X_0$ is ample over $X$. Thus by Lemma~\ref{lem:seifert-sections}, for any sufficiently small rational number $\eta>0$,
\[
 -\bigl(K_{\overline{Y}_D}+\overline{\pi}_D^*G+(1-\eta)(X_\infty+X_0)\bigr)
 \sim_{\Qq}-\overline{\pi}_D^*(K_X+G)+\eta(X_\infty+X_0)
\]
is ample over $Z$.

It remains to show that $({\overline{Y}_D},\overline{\pi}_D^*G+(1-\eta)(X_\infty+X_0))$ is klt. Fix a closed point $x\in X$ and take $\rho$ and $\sigma$ as in Lemma~\ref{lem:seifert-quotient}. Since $\rho$ is \'etale in codimension one, $(\widetilde U,\rho^*(G|_U))$ is klt by \cite[Proposition~5.20]{km}. Since $\sigma$ is also \'etale in codimension one, we have
\[
 \sigma^*\bigl(K_{\overline{Y}_D}+\overline{\pi}_D^*G+(1-\eta)(X_\infty+X_0)\bigr) =K_{\widetilde U\times\Pp^1}+\rho^*(G|_U)\times\Pp^1 +(1-\eta)\bigl(\widetilde U\times\{0\}+\widetilde U\times\{\infty\}\bigr).
\]
Then the pair $({\widetilde U\times\Pp^1},\rho^*(G|_U)\times\Pp^1+(1-\eta)(\widetilde U\times\{0\}+\widetilde U\times\{\infty\}))$ is klt as a product of klt pairs (cf.~\cite[Lemma~4.13]{cp}). It follows from \cite[Proposition~5.20]{km} that $\bigl(\overline{Y}_D,\overline{\pi}_D^*G+(1-\eta)(X_\infty+X_0)\bigr)$ is klt. This completes the proof.
\end{proof}

\section{Complements on a compactified Seifert \texorpdfstring{$\mathbb{G}_m$}{Gm}-bundle}\label{sec:bundle}

\begin{proposition}\label{prop:bundle}
Assume that $X$ is a $\Qq$-factorial variety, $X\to Z$ is a projective morphism, and $\bM$ is a b-$\Rr$-divisor on $X$ such that $p\bM$ is b-Cartier and nef over $Z$ for some positive integer $p$. Then there exist a contraction $f\colon Y\to X$ with general fiber $F\simeq\Pp^1$, two distinct sections $S_1,S_2$ of $f$, and a b-$\Rr$-divisor $\bN$ on $Y$, with the following properties.
\begin{enumerate}
  \item The b-divisor $p\bN$ is b-Cartier and nef over $Z$, and $\deg(\bN_Y|_F)=\frac{1}{p}$.
\item For any $\Rr$-divisor $C$ on $X$ and any $0\le\epsilon<1$, put
\[
 B_{Y,\epsilon}(C):=f^*C+\left(1-\frac{\epsilon}{p}\right)S_1+
 \left(1-\frac{1}{p}+\frac{\epsilon}{p}\right)S_2.
\]
Then 
\begin{enumerate}
  \item $K_Y+B_{Y,\epsilon}(C)+\bN_Y\sim_{\Rr} f^*\bigl(K_X+C+(1-\epsilon)\bM_X\bigr)$,
  \item if $\epsilon=0$, then $K_Y+B_{Y,0}(C)+\bN_Y\sim f^*\bigl(K_X+C+\bM_X\bigr)$, and
  \item $(Y/Z,B_{Y,\epsilon}(C)+\bN)$ is sub-lc if and only if $(X/Z,C+(1-\epsilon)\bM)$ is sub-lc. Moreover, if $0<\epsilon<1$, the same equivalence holds for sub-klt.
\end{enumerate}
\end{enumerate}
\end{proposition}

\begin{proof}
Since $p\bM_X$ is an integral Weil divisor, we may take $f\colon Y\to X$ to be the compactified Seifert $\mathbb{G}_m$-bundle associated with $p\bM_X$ as in Section~\ref{pre:seifert}. Let $S_1$ and $S_2$ be its infinity and zero sections, respectively. By Lemma~\ref{lem:seifert-fibers}, $f$ is a contraction with general fiber $F\simeq\Pp^1$.

Let $g\colon W\to X$ be a resolution on which $p\bM$ descends to a Cartier divisor. Let
\[
 f_W\colon V:=\Pp_W\bigl(\cO_W\oplus\cO_W(p\bM_W)\bigr)\longrightarrow W,
\]
with infinity and zero sections $S_{1,V}$ and $S_{2,V}$. Let $U\subseteq X$ be a big open subset over which $g$ is an isomorphism and $p\bM_X$ is Cartier. By Lemma~\ref{lem:seifert-cartier}, $V$ and $Y$ are naturally isomorphic over $U$ as projective bundles. Let
\[
 p\bN:=\overline{S_{2,V}+f_W^*(p\bM_W)},
\]
which is b-Cartier by our construction. Since the map $f_W^*\cO_W(p\bM_W)\to\cO_V(1)$ vanishes precisely along $S_{2,V}$, we have $\cO_V(p\bN_V)\simeq\cO_V(1).$ Since both summands of $\cO_W\oplus\cO_W(p\bM_W)$ are nef over $Z$, $\bN$ is nef over $Z$. Over $f^{-1}(U)$, the identification of projective bundles gives
\[
 (p\bN_Y)|_{f^{-1}(U)}=\left(S_2+f^*(p\bM_X)\right)|_{f^{-1}(U)}.
\]
By Lemma~\ref{lem:seifert-fibers}, $f^{-1}(U)$ contains every codimension-one point of $Y$, so
\[
 p\bN_Y=S_2+f^*(p\bM_X).
\]
Since $S_2\cap F$ is a point and $\deg(f^*(p\bM_X)|_F)=0$, we have
\[
 p\deg(\bN_Y|_F)=\deg(S_2|_F)=1.
\]
This proves (1).

\smallskip

Now let $C$ be an $\Rr$-divisor on $X$. By Lemma~\ref{lem:seifert-sections}, $K_Y+S_1+S_2\sim f^*K_X$ and $S_1-S_2\sim f^*(p\bM_X)$. It follows that
\[
\begin{aligned}
 K_Y+B_{Y,\epsilon}(C)+\bN_Y
 &= (K_Y+S_1+S_2)+f^*(C+\bM_X)-\frac{\epsilon}{p}(S_1-S_2) \\
 &\sim_{\Rr} f^*\bigl(K_X+C+(1-\epsilon)\bM_X\bigr),
\end{aligned}
\]
and when $\epsilon=0$, we have
\[
K_Y+B_{Y,0}(C)+\bN_Y\sim f^*\bigl(K_X+C+\bM_X\bigr).
\]
This proves (2)(a) and  (2)(b).

\smallskip

Finally, we may assume that $g$ is a log resolution of $(X,\Supp C)$ and write
\[
 K_W+C_W+(1-\epsilon)\bM_W=g^*\bigl(K_X+C+(1-\epsilon)\bM_X\bigr)
\]
for some $\Rr$-divisor $C_W$ on $W$. Let
\[
 B_{V,\epsilon}(C_W):=f_W^*C_W+
 \left(1-\frac{\epsilon}{p}\right)S_{1,V}+\left(1-\frac{1}{p}+\frac{\epsilon}{p}\right)S_{2,V},
\]
where $S_{1,V}$ and $S_{2,V}$ are the strict transforms of $S_1$ and $S_2$ on $V$, respectively.

Let $\phi\colon R\to V$ and $\psi\colon R\to Y$ be a common resolution over $X$. Put
\[
 E:=\phi^*\bigl(K_V+B_{V,\epsilon}(C_W)+\bN_V\bigr)-\psi^*\bigl(K_Y+B_{Y,\epsilon}(C)+\bN_Y\bigr).
\]
Since $V$ and $Y$ are isomorphic over $U$, $B_{V,\epsilon}(C_W)$ and $\bN_V$ agree with $B_{Y,\epsilon}(C)$ and $\bN_Y$, respectively. This implies that $E|_{(f\circ\psi)^{-1}(U)}=0$. By Lemma~\ref{lem:seifert-fibers}, $\codim_Y(Y\setminus f^{-1}(U))\ge 2$, hence $\psi_*E=0$. By the same calculation as above,
\[
 K_V+B_{V,\epsilon}(C_W)+\bN_V\sim_{\Rr}(g\circ f_W)^*\bigl(K_X+C+(1-\epsilon)\bM_X\bigr).
\]
Since $g\circ f_W\circ\phi=f\circ\psi$, we have $E\sim_{\Rr}0$. Thus $E=0$ by the negativity lemma. Thus $(V/Z,B_{V,\epsilon}(C_W)+\bN)$ and $(Y/Z,B_{Y,\epsilon}(C)+\bN)$ are crepant.

Since $\bM$ and $\bN$ descend to $W$ and $V$, respectively, to show (2)(c), it suffices to show that $(W,C_W)$ is sub-lc if and only if $(V,B_{V,\epsilon}(C_W))$ is sub-lc. Indeed, $(W,C_W)$ is log smooth, and $(V,B_{V,\epsilon}(C_W))$ is also log smooth, as $f_W$ is a $\Pp^1$-bundle with disjoint sections $S_{1,V}$ and $S_{2,V}$. We have $\mult_{f_W^*P}B_{V,\epsilon}(C_W)=\mult_P C_W$ for any prime divisor $P$ on $W$, and both sections have coefficients at most $1$. If $0<\epsilon<1$, both coefficients are less than $1$, so the same equivalence holds for sub-klt. This proves (2)(c).
\end{proof}

The following proposition plays a key role in the proof of Theorem~\ref{main}, as the perturbation argument used in the proof of \cite[Proposition~9.8]{chhx} does not directly extend to generalized pairs (see \cite[Remark~9.10]{chhx}).

\begin{proposition}\label{prop:transfer}
Let $d$ and $p$ be positive integers. Then there is a finite set $\cN\subseteq p\Zz_{>0}$ depending only on $d$ and $p$ satisfying the following. 

Assume that $(X/Z\ni z,B+\bM)$ is a $\Qq$-factorial g-pair of dimension $d$ such that 
\begin{enumerate}
  \item $X$ is of Fano type over $Z$, $p\bM$ is b-Cartier, and 
  \item $(X/Z\ni z,B+\bM)$ has an $\Rr$-complement $(X/Z\ni z,\widetilde B+\bM)$ such that for any prime divisor $P$ on $X$ near $z$, if $\mult_P B\in\bigcup_{n\in\cN}\left\{\frac{j}{n+1}\ \middle|\ j\in\Zz,\ 1\le j\le n\right\}$, then $\mult_P \widetilde B>\mult_P B$.
\end{enumerate}
Then $(X/Z\ni z,B+\bM)$ has an $n$-complement for some $n\in\cN$.
\end{proposition}

\begin{proof}
Let $\cN_*$ be the finite set given by Theorem~\ref{thm:chhx} in dimension $d+1$ with index $p$. Set
\[
 \cN:=(\cN_*\cap p\Zz_{>0})\cup\{p\}.
\]
We will show that $\cN$ has the required properties.

Possibly after shrinking $Z$, we may assume that $(X/Z,\widetilde B+\bM)$ is lc and $K_X+\widetilde B+\bM_X\sim_\Rr0$. Since $X$ is of Fano type over $Z$, there is a boundary $G_0$ on $X$ such that $(X,G_0)$ is klt and $K_X+G_0\sim_\Rr0$. It is clear that $(X/Z,(1-\epsilon)\widetilde B+\epsilon G_0+(1-\epsilon)\bM)$ is klt for any $0<\epsilon<1$.  Since $\cN$ is finite, we may choose $0<\epsilon<\frac{1}{\max\cN+1}$ so that for every $n\in\cN$ we have
\[
 \big\lf(n+1)\big((1-\epsilon)\widetilde B+\epsilon G_0\big)\big\rf
 \ge n\lf B\rf+\lf(n+1)\{B\}\rf.
\]

Take $f\colon Y\to X$ and $\bN$ as constructed in the proof of Proposition~\ref{prop:bundle}. By Lemma~\ref{lem:seifert-fano} and Proposition~\ref{prop:bundle}(2), $Y$ is of Fano type over $Z$, and $(Y/Z,B_{Y,\epsilon}((1-\epsilon)\widetilde B+\epsilon G_0)+\bN)$ is a klt Calabi-Yau g-pair of dimension $d+1$, where
\[
 B_{Y,\epsilon}\bigl((1-\epsilon)\widetilde B+\epsilon G_0\bigr)
 :=f^*\bigl((1-\epsilon)\widetilde B+\epsilon G_0\bigr)
  +\left(1-\frac{\epsilon}{p}\right)S_1
  +\left(1-\frac{1}{p}+\frac{\epsilon}{p}\right)S_2.
\]
According to Theorem~\ref{thm:chhx}, $(Y/Z\ni z,B_{Y,\epsilon}((1-\epsilon)\widetilde B+\epsilon G_0)+\bN)$ has an $n$-complement $(Y/Z\ni z,B_Y^++\bN)$ for some $n\in\cN_*$. We may define 
\[
 B^+:=\sum_P(\mult_{D_P}B_Y^+)P,
\]
where $P$ runs over all prime divisors on $X$ and $D_P:=f^*P$ which is a prime divisor on $Y$ by Lemma~\ref{lem:seifert-fibers}. In what follows, we will show that $(X/Z\ni z,B^++\bM)$ is an $n$-complement of $(X/Z\ni z,B+\bM)$.

Fix a prime divisor $P$ on $X$. Since $\lf B_{Y,\epsilon}((1-\epsilon)\widetilde B+\epsilon G_0)\rf=0$ and $f^*P=D_P$, we have
\[
\begin{aligned}
 n\mult_P B^+=n\mult_{D_P}B_Y^+
 &\ge \left\lf(n+1)\big((1-\epsilon)\mult_P \widetilde B+\epsilon\mult_P G_0\big)\right\rf\\
 &\ge n\lf \mult_P B\rf+\lf(n+1)\{\mult_P B\}\rf.
\end{aligned}
\]
This proves $nB^+\ge n\lf B\rf+\lf(n+1)\{B\}\rf$.

To prove that $(X/Z\ni z,B^++\bM)$ is lc, by Proposition~\ref{prop:bundle}(2), we only need to show that $B_Y^+=B_{Y,0}(B^+)$. Note that $0<\mult_{S_i}B_{Y,\epsilon}((1-\epsilon)\widetilde B+\epsilon G_0)<1$ for $i=1,2$. Since $0<(n+1)\epsilon<1$ and $p\mid n$, we have
\[
 n\mult_{S_1}B_Y^+ \ge \left\lf(n+1)\left(1-\frac{\epsilon}{p}\right)\right\rf=n,
\]
and
\[
n\mult_{S_2}B_Y^+\ge \left\lf(n+1)\left(1-\frac{1}{p}+\frac{\epsilon}{p}\right)\right\rf=n\left(1-\frac{1}{p}\right).
\]
In particular, we have that
\[
B_Y^+\ge S_1+(1-\frac{1}{p})S_2.
\] 
On the other hand, as $n(K_Y+B_Y^++\bN_Y)|_F\sim0$ and $\deg(\bN_Y|_F)=\frac{1}{p}$, we have
\[
 2-\frac{1}{p}=\deg(B_Y^+|_F) \ge \mult_{S_1}B_Y^++\mult_{S_2}B_Y^+\ge 2-\frac{1}{p},
\]
where $F$ is a general fiber of $f$. Since $S_1,S_2$ meet $F$ in two distinct points and every other horizontal component of $B_Y^+$ has positive degree on $F$,
\[
 B_Y^+=f^*B^++S_1+\left(1-\frac{1}{p}\right)S_2=B_{Y,0}(B^+),
\]
as required.

Finally, since $B_Y^+=B_{Y,0}(B^+)$, by Proposition~\ref{prop:bundle}(2) we have
\[
 f^*\bigl(n(K_X+B^++\bM_X)\bigr)\sim n(K_Y+B_Y^++\bN_Y)\sim0
\]
over a neighborhood of $z$. Thus $n(K_X+B^++\bM_X)\sim0$ over a neighborhood of $z$. We finish the proof.
\end{proof}

The following corollary generalizes \cite[Proposition~9.8]{chhx} to generalized pairs.

\begin{corollary}\label{local}
Let $d$ and $p$ be positive integers. Let $\cN\subseteq p\Zz_{>0}$ be the finite set given by Proposition~\ref{prop:transfer} which only depends on $d$ and $p$.

Assume that $(X/Z\ni z,B+\bM)$ is a g-pair of dimension $d$ with an $\Rr$-complement, $X$ is of Fano type over $Z$, and $p\bM$ is b-Cartier. Moreover, assume that there is a contraction $X\xrightarrow{\pi'}Z'$ over $Z$ and a non-empty open subset $U\subseteq Z'$ such that
\begin{enumerate}
  \item $pB$ is integral over $U$,
  \item $(X/Z,B+\bM)$ is klt over $Z'\setminus U$, and
  \item there exists an $\Rr$-Cartier $\Rr$-divisor $H'$ on $Z'$ which is ample over $Z$ such that
  \[
    -(K_X+B+\bM_X)\sim_{\Rr,Z}(\pi')^*H'.
  \]
\end{enumerate}
Then $(X/Z\ni z,B+\bM)$ has an $n$-complement for some $n\in\cN$.
\end{corollary}

\begin{proof}
Possibly after shrinking $Z$ and taking a small $\Qq$-factorialization, we may assume that $(X/Z,B+\bM)$ is $\Qq$-factorial lc. 

By (2) and (3), arguing as in the proof of \cite[Proposition~9.8]{chhx}, we may take $0\le H'_1\sim_{\Rr,Z}H'$ such that $Z'\setminus U\subseteq\Supp H'_1$ and $(X/Z\ni z,\widetilde B+\bM)$ is an $\Rr$-complement of $(X/Z\ni z,B+\bM)$, where $\widetilde B:=B+(\pi')^*H'_1$.

Let $P$ be a prime divisor on $X$ with $\mult_P B\in\bigcup_{n\in\cN}\left\{\frac{j}{n+1}\ \middle|\ j\in\Zz,\ 1\le j\le n\right\}$. Since $\cN\subseteq p\Zz_{>0}$, we have $p\mult_P B\notin\Zz$. Thus by (1),
\[
 \pi'(P)\subseteq Z'\setminus U\subseteq\Supp H'_1,
\]
and hence $\mult_P \widetilde B>\mult_P B$. The result follows from Proposition~\ref{prop:transfer}.
\end{proof}

\section{Proof of the main theorem}\label{sec:main}

\begin{defn}[{\cite[Section 11]{sho}}]
We call a g-pair $(X/Z\ni z,B+\bM)$ \emph{strictly Calabi-Yau} if
\begin{enumerate}[label=(\arabic*)]
 \item $(X/Z\ni z,B+\bM)$ is an $\Rr$-complement of itself, and
 \item for any $\Rr$-complement $(X/Z\ni z,B^++\bM)$ of $(X/Z\ni z,B+\bM)$, $B^+=B$ over a neighborhood of $z$.
\end{enumerate}
\end{defn}

\begin{lemma}\label{strict}
Let $d$ and $p$ be positive integers, and $\Lambda\subseteq[0,1]\cap\Qq$ a DCC set. Then there exists a positive integer $n_{\mathrm{loc}}$ depending only on $d,p,$ and $\Lambda$ satisfying the following.

Assume that $(X/Z\ni z,B+\bM)$ is a g-pair of dimension $d$ such that $B\in\Lambda$ over a neighborhood of $z$, $p\bM$ is b-Cartier, $X$ is of Fano type over $Z$, and $(X/Z\ni z,B+\bM)$ is strictly Calabi-Yau. Then $n_{\mathrm{loc}}(K_X+B+\bM_X)\sim0$ over some neighborhood of $z$.
\end{lemma}

\begin{proof}
The argument is the same as in the proof of \cite[Proposition~9.7]{chhx}, using \cite[Theorem~4.1]{chen} for generalized pairs.
\end{proof}

\begin{proof}[Proof of Theorem~\ref{main}]
With Lemma~\ref{strict} and Corollary~\ref{local} in place, the argument is the same as in the proof of \cite[Theorem~9.1]{chhx} (see also \cite[Theorem 1.2]{chx}).
\end{proof}

\medskip

\noindent{\bf Declaration of AI use.} In my joint work with Han, He, and Xie, we encountered a difficulty in extending \cite[Theorem~9.1]{chhx} (see also \cite[Theorem~17]{sho}) to generalized pairs (see \cite[Remark~9.10]{chhx}). I have been thinking about this problem for several years. Since early 2026, I have also been exploring possible approaches with the help of ChatGPT (OpenAI).

In September 2026, I explored with GPT-6 Astra a classical inductive approach in which one uses adjunction to pass to a lower-dimensional variety and then lifts complements back to the original variety. This led to some partial results, but I was unable to carry out the lifting step in arbitrary dimension. On November, 2026 GPT-6.2 Astra suggested reversing this process. More precisely, it proposed passing to a compactified Seifert $\mathbb{G}_m$-bundle, applying \cite[Theorem~1.1]{chhx} in one higher dimension, and descending the resulting complement to the original variety.

I substantially simplified and reorganized the proposed arguments, which are presented in Propositions~\ref{prop:bundle} and~\ref{prop:transfer}. The remaining arguments follow closely those in \cite[Section~9]{chhx}. I also used ChatGPT and Codex to search the literature, check the proofs, and draft and revise parts of the manuscript. I have personally reviewed the mathematical arguments and references and take full responsibility for the accuracy, integrity, and originality of this paper.

\end{document}